\pdfoutput=1
\documentclass[11pt,a4paper]{article}
\usepackage[T1]{fontenc}
\usepackage{lmodern}
\usepackage[a4paper,textwidth=6.15in,top=26mm,bottom=28mm,footskip=30pt]{geometry}
\usepackage{amsmath,amssymb,amsthm,mathtools}
\usepackage{graphicx,booktabs,array,caption,xcolor,needspace}
\usepackage[numbers,sort&compress]{natbib}
\usepackage{microtype}
\definecolor{link}{HTML}{1B4F8A}
\usepackage[unicode,colorlinks=true,linkcolor=link,citecolor=link,urlcolor=link,bookmarksnumbered=true,hyperfootnotes=false]{hyperref}
\usepackage{bookmark}
\hypersetup{pdftitle={Likelihood guidance across forecast distributions in Lorenz--63 diffusion data assimilation},pdfauthor={Weiqi Tao, Junle He and Fu Zhang}}
\newcommand{\doi}[1]{\href{https://doi.org/#1}{doi:\nolinkurl{#1}}}
\newcommand{\arx}[1]{\href{https://arxiv.org/abs/#1}{arXiv:#1}}
\newcommand{\E}{\mathbb E}

\newcommand{\N}{\mathcal N}
\newcommand{\Dn}{D_{\mathrm n}}

\newcommand{\tr}{^{\mathsf T}}
\newcommand{\PiG}{$\Pi$GDM}
\DeclareMathOperator{\Var}{Var}
\DeclareMathOperator{\Cov}{Cov}
\newcommand{\gname}[1]{\ifcase#1\or Near-Gaussian\or Wings, $x_1$\or Wings, $x_3$\or Skewness\or Kurtosis\or Tracer, $q$\or Tracer, $x_3$\fi}
\newcommand{\grouphead}{Group}
\newcommand{\Keywords}[1]{\par\medskip\begingroup\small\noindent\textbf{Keywords:}\enspace #1.\par\endgroup}
\newcommand{\Aff}[1]{\textsuperscript{#1}}
\newcommand{\Affil}[2]{\par\textsuperscript{#1}#2}
\newcommand{\Mail}[1]{\href{mailto:#1}{\texttt{#1}}}
\newcommand{\Note}[2]{\begingroup\renewcommand{\thefootnote}{#1}\footnotetext{#2}\endgroup}
\newcommand{\PaperTitle}[4]{%
 \begin{center}
 {\LARGE #1\par}
 \vspace{16pt}{\large #2\par}
 \vspace{9pt}{\small\itshape #3\par}
 \end{center}#4\vspace{2pt}}
\numberwithin{equation}{section}
\newtheorem{proposition}{Proposition}[section]
\makeatletter\renewcommand\NAT@spacechar{~}\makeatother
\begin{document}
\pagestyle{plain}
\PaperTitle{Likelihood guidance across forecast distributions\\in Lorenz--63 diffusion data assimilation}{Weiqi Tao\Aff{1}, Junle He\Aff{1} and Fu Zhang\Aff{2,*}}{\Affil{1}{Fudan University, Shanghai, China}\Affil{2}{University of Shanghai for Science and Technology, Shanghai, China}}{\Note{*}{Corresponding author. Email: \Mail{fuzhang82@gmail.com}.}\Note{}{Fu Zhang's research is supported by the National Natural Science Foundation of China (No.~42450269).}}
\begin{abstract}
We compare six methods for guiding diffusion sampling in a single analysis step, using 320 forecasts of the Lorenz--63 system. The forecasts are selected for near-Gaussian marginals, two separated wings, skewness, high kurtosis or a concentration of tracer values near zero. Gaussian kernel estimates of these forecasts give analytic reference posteriors for 1,344 cases at three signal-to-noise ratios. For near-Gaussian forecasts, moment matching posterior sampling and sequential Monte Carlo both attain median energy distances close to the scale of independent posterior sampling. At the lowest signal-to-noise ratio, the paired distance ratios of pseudoinverse guidance to moment matching are 0.92 in the skewness group and 1.02 in the kurtosis group; at the highest ratio, moment matching gives the smaller distance in 61 of 64 cases in each group. Sequential Monte Carlo with moment-matched proposals has the lowest median normalized energy distance in 15 of 21 settings. Only eight settings select the same method by median distance and by mean continuous ranked probability score against the simulated state.
\end{abstract}

\section{Introduction}\label{sec:intro}
A short forecast started from a localized ensemble can have nearly Gaussian marginals. As the ensemble evolves, its distribution may become asymmetric, spread along a curved set or split into distinct groups, and such changes occur even in the three-dimensional Lorenz system \citep{lorenz1963}. For a diffusion sampler the shape of this distribution matters at every denoising step. A linear Gaussian likelihood is easy to evaluate at a clean state, but at a noisy state it must be averaged over the conditional distribution of the clean state. Moment approximations to this average can make quite different errors from one forecast to another.

In ensemble data assimilation the forecast is itself conditional on past observations \citep{evensen1994,gordon1993}. Diffusion methods can either represent a distribution over trajectories \citep{rozet2023sda} or use the current ensemble to estimate a score at the analysis time \citep{bao2024ensf}. In the second setting, a Gaussian kernel density estimate (KDE) lets the forecast score be evaluated directly. \citet{binder2026} obtain a conditional score from a joint kernel estimate of states and observations. We instead fit the forecast alone and specify a linear observation with Gaussian noise. The component updates of a Gaussian mixture filter \citep{alspach1972,gmf} then provide both a sampling reference and an exact likelihood score for the fitted model.

Approximate likelihood scores have also been studied when the prior is known. \citet{finzi2023} approximate the likelihood of a linear constraint in a dynamical system with conditional moments, and \citet{boys2024tmpd} and \citet{rozet2024mmps} examine moment approximations on Gaussian mixtures. \citet{zach2026} assess likelihood approximations for sparse signals by Gibbs sampling. In a finite-sample model, \citet{burns2026} show that approximate samplers can retain prior modes that carry little posterior mass.

We compare diffusion posterior sampling (DPS), a fixed-gain variant (DPSG), pseudoinverse-guided diffusion (\PiG{}), an ensemble score filter (EnSF) correction, moment matching posterior sampling (MMPS) and a sequential Monte Carlo (SMC) sampler. All six receive the same forecast. We assess their joint posterior samples and their marginal scores against the simulated state. For the four methods that share a covariance direction, we also compare the updates at identical noisy states.

Four findings organize the study:
\begin{itemize}\setlength{\itemsep}{2pt}\setlength{\parskip}{0pt}
\item \emph{Variance mismatch grows with signal-to-noise ratio.} In forecasts selected for skewness or kurtosis, replacing the isotropic variance approximation (\PiG{}) with conditional moment matching (MMPS) makes little difference at low signal-to-noise ratio ($\theta=1$), but produces a clear advantage as observation noise decreases ($\theta=16$; Section~\ref{sec:skew}).
\item \emph{Observation direction governs multimodal difficulty.} On the same two-wing forecasts, MMPS remains near the reference sampling scale when observing $x_3$ (which preserves reflection symmetry) yet suffers large errors when observing $x_1$, primarily from miscalibrated wing weights, whereas twisted SMC stays near the sampling scale across all 21 settings (Sections~\ref{sec:typical} and~\ref{sec:wings}; Appendix~\ref{app:wings}).
\item \emph{Sampling accuracy cannot remove prior support error.} For the positive tracer, Gaussian kernel smoothing assigns substantial posterior probability to negative values, which accurate samplers reproduce alongside the fitted posterior (Section~\ref{sec:tracer}).
\item \emph{Evaluation metrics and local errors diverge from final joint accuracy.} Marginal CRPS against a single simulated state selects the same method as joint posterior energy distance in only 8 of 21 settings, and single-state displacement error accounts for only part of the discrepancy at the end of reverse sampling (Sections~\ref{sec:truth} and~\ref{sec:local}).
\end{itemize}

\section{Construction of the analysis cases}\label{sec:cases}
\subsection{Dynamics and observation histories}\label{sec:dyn}
Let $F_\Delta$ denote one classical fourth-order Runge--Kutta step of length $\Delta=0.025$ for the vector field
\begin{equation}
 f(x)=\bigl(10(x_2-x_1),\ x_1(28-x_3)-x_2,\ x_1x_2-\tfrac83 x_3\bigr)\tr .
 \label{eq:lor}
\end{equation}
We set $x^{k+1}=F_\Delta(x^k)+\sqrt{\Delta}\,\xi^k$, with innovations independent in time and across coordinates. Their entries are either standard normal or Student $t_3$ divided by $\sqrt3$, so that both models have the same variance. The time step and the Gaussian noise covariance follow \citet[Sec.~4.1]{rozet2023sda}. A third model adds a positive passive tracer $q$ to the Gaussian system. With $s_k=(1+\exp[-2(x_3^k-34)])^{-1}$ and independent standard normal $\nu_k$, the tracer evolves as
\begin{equation}
 q^{k+1}=\left[q^k+s_k(1-q^k)(1-e^{-40\Delta})
 -(1-s_k)q^k(1-e^{-8\Delta})\right]e^{0.1\nu_k-0.005}.
 \label{eq:tracer}
\end{equation}
This produces frequent small positive values together with episodes of larger amplitude. The multiplicative noise leaves the conditional mean unchanged, and the tracer has no atom at zero.

We work in fixed climatological coordinates $\tilde x=(x-b)/c$, with componentwise division, $b=(0,0,25)$ and $c=(8,9,8.6)$. The scales, the initial Gaussian law and the diffusion schedule follow the SDA implementation of \citet{rozet2023sda}.\footnote{\href{https://github.com/francois-rozet/sda/tree/c10dacb7025295fd6d9f8f65b28f9a9e02d71315}{\texttt{francois-rozet/sda}, \texttt{c10dacb}}. See \texttt{sda/mcs.py} and \texttt{sda/score.py}.} For $q$ the corresponding constants, estimated from the initial pool, are 0.257581 and 0.324081. Historical observations measure one standardized coordinate with independent centered Gaussian noise. Table~\ref{tab:hist} lists the five histories; the first two use the coordinates, intervals and noise levels of two schemes in \citet[Sec.~4.1]{rozet2023sda}. When the initial distribution and the innovations are symmetric, observing only $x_3$ preserves reflection symmetry in law. Multimodal distributions under this history have been studied in Lorenz--63 filtering \citep{aljarrah2025,binder2026}. Finite ensembles may still depart from the symmetry.

\begin{table}[!htbp]\centering\small\renewcommand{\arraystretch}{1.09}\setlength{\tabcolsep}{3pt}
\caption{Forecast construction. Intervals are in model steps, and the noise column gives a standard deviation in climatological units. Counts give the eligible forecasts out of 300 for seeds 0, 1 and 2. The last column lists the coordinates observed in separate analyses.}\label{tab:hist}
\setlength{\tabcolsep}{4.5pt}
\begin{tabular*}{\linewidth}{@{\extracolsep{\fill}}llrrlcl@{}}
\toprule
Model & History & Interval & Noise & Selection & Eligible & Analysis\\ \midrule
Gaussian & $x_1$ & 8 & 0.05 & Near-Gaussian & 226, 212, 211 & $x_1$\\
Gaussian & $x_3$ & 4 & 0.10 & Two wings & 215, 217, 198 & $x_1$, $x_3$\\
Gaussian & $x_1$ & 20 & 0.10 & Skewness & 118, 121, 129 & $x_1$\\
Student & $x_1$ & 20 & 0.10 & Kurtosis & 122, 122, 136 & $x_1$\\
Tracer & $x_1$ & 40 & 0.10 & Near zero & 84, 79, 74 & $q$, $x_3$\\
\bottomrule
\end{tabular*}
\end{table}

A bootstrap particle filter \citep{gordon1993} propagates $2^{20}$ particles per history and resamples systematically whenever the effective sample size falls below half the population. At model steps $k=800+40j$, $j=1,\ldots,300$, we save $K=10{,}000$ equally weighted members, obtained by systematic resampling from the forecast immediately before the scheduled observation. We call this collection a forecast snapshot. The reference filter then assimilates its scheduled observation and continues. Each analysis in the comparison uses a new observation of the same simulated state, and its output never enters the reference filter.

\subsection{Selection and pairing}\label{sec:select}
Screening uses the unsmoothed forecasts. Write $m_w$ for the smaller of the fractions with $\tilde x_1>0$ and $\tilde x_1<0$, and $L$ for the difference between the empirical 95th and 5th percentiles. Define
\[
 B(a)=\{m_w\ge a,\ \Pr(|\tilde x_1|<0.25)\le0.20,\ L(\tilde x_1)\ge1\}.
\]
Here $\Pr$ denotes an ensemble fraction, and skewness and excess kurtosis use empirical central moments without bias correction. The two-wing group satisfies $B(0.2)$. The near-Gaussian group requires $m_w<0.05$, together with absolute skewness below 0.5 and excess kurtosis below 1 in each of the first three coordinates. The skewness and kurtosis groups exclude $B(0.05)$ and require, respectively, absolute skewness of at least 0.5 or excess kurtosis of at least 2 in $x_1$. For the tracer we require $0.2\le\Pr(q<0.05)\le0.85$, $\Pr(q>0.3)\ge0.1$ and $L(q)\ge0.25$ in physical units. The group labels describe selection criteria only; they imply neither unimodality nor a particular tail law.

Eligible times are sampled without replacement: eight per history for development (seed 0) and 32 per history for each evaluation seed (1 and 2). Each of the $5\times64=320$ evaluation forecasts is used at three noise levels, and two histories each supply a second observation direction. The resulting seven groups yield $7\times3\times64=1{,}344$ analyses per method. Forecasts from one run share a history, and within a seed the three Gaussian histories use the same simulated trajectory.

The groups overlap in their marginal characteristics. The median absolute skewness of $x_1$ is 0.052, 1.241 and 1.708 in the near-Gaussian, skewness and kurtosis groups, respectively. Of the 64 skewness forecasts, 40 also have excess kurtosis of at least 2; of the 64 kurtosis forecasts, 55 also have absolute skewness of at least 0.5. Because the last two groups also differ in innovation law, comparing them does not isolate the effect of a single moment. In the two-wing group the median smaller wing fraction is 0.495. For the tracer, the median fractions below 0.05 and above 0.3 are 0.359 and 0.225.

\subsection{Forecast density and analysis observations}\label{sec:kde}
For each snapshot we center the climatological coordinates at their ensemble mean and divide them by their ensemble standard deviations, using divisor $K$ in each variance. Let $z_i$ denote the resulting members and $d_z$ the dimension. In these coordinates the density assigned to the clean state $Z$ is
\begin{equation}
 p_f(z)=K^{-1}\sum_{i=1}^K \varphi_{d_z}(z;z_i,h^2 I),\qquad
 h=0.1\left(\frac{4}{(d_z+2)K}\right)^{1/(d_z+4)}.
 \label{eq:kde}
\end{equation}
Here $\varphi_{d_z}$ denotes a Gaussian density. The multivariate normal-reference bandwidth factor of \citet{silverman1986} is multiplied by 0.1, a value determined on the development data (Appendix~\ref{app:sampler}).

\begin{figure}[!htbp]\centering
\includegraphics[width=\linewidth]{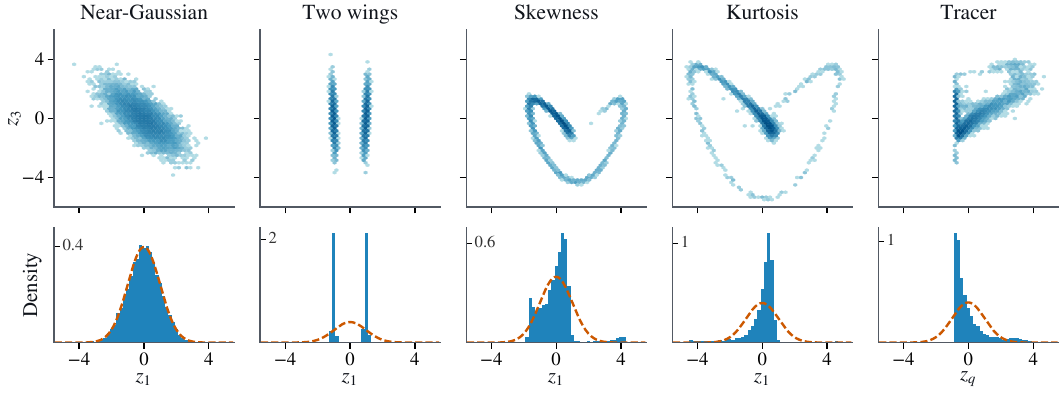}
\caption{Forecasts before kernel smoothing, in the coordinates of \eqref{eq:kde}. Darker bins contain more members. The lower panels show the marginal densities, each on its own vertical scale, with a standard normal density (dashed) for comparison. From left to right, the seed and candidate index are $(2,163)$, $(1,253)$, $(2,129)$, $(1,78)$ and $(1,249)$.}\label{fig:forecasts}
\end{figure}

Figure~\ref{fig:forecasts} illustrates the variation that remains after standardization. To choose the examples, we rank the forecasts in each group by the absolute skewness and excess kurtosis of $x_1$; for two wings we use $m_w$ and the central fraction in $B$ instead, and for the tracer the two threshold fractions. Each example has the rank pair closest to $(32.5,32.5)$ in Euclidean distance, with ties given average ranks. Sampler outputs play no role in this choice.

For a selected coordinate $A=e_v\tr$ and the simulated state $z^\dagger$ in snapshot coordinates, the new observation is
\begin{equation}
 y=Az^\dagger+\sqrt R\,\epsilon,\qquad
 R=\frac{\Var_{p_f}(AZ)}{\theta}=\frac{1+h^2}{\theta},\qquad
 \epsilon\sim\N(0,1),\quad \theta\in\{1,4,16\}.
 \label{eq:obs}
\end{equation}
For a given forecast and coordinate the same $\epsilon$ is reused across strengths, while different coordinates have separate draws. All methods receive the same $y$ in a case. Because the signal-to-noise ratio $\theta$ is defined as a ratio of variances, the mutual information under the fitted model still depends on the distribution of $AZ$.

Under the working model $Y=AZ+\sqrt R\,\epsilon$, Gaussian mixture conditioning \citep{gmf} gives the posterior weight, mean and covariance of component $i$ as
\begin{equation}
 \begin{aligned}
 w_i(y)&\propto \varphi_1(y;Az_i,R+h^2),\qquad \sum_i w_i(y)=1,\\
 b_i(y)&=z_i+\frac{h^2 A\tr}{R+h^2}(y-Az_i),&
 P_h&=h^2 I-\frac{h^4}{R+h^2}A\tr A .
 \end{aligned}\label{eq:posterior}
\end{equation}
Sampling a component and then drawing from $\N(b_i,P_h)$ yields an independent reference draw, which is exact for the finite KDE. The simulated state in \eqref{eq:obs}, however, comes from the dynamical model. Agreement with this target and accuracy against the state are therefore separate criteria.

\section{Likelihood guidance and evaluation}\label{sec:methods}
\subsection{A common denoising problem}\label{sec:denoise}
Let $X_t=\mu_t Z+\sigma_t\xi$, where $\xi\sim\N(0,I)$ is independent of the state and the measurement error. The diffusion time $t\in[0,1]$ is distinct from the model step $k$. At $X_t=u$ write
\[
 m=\E[Z\mid u],\quad C=\Cov(Z,AZ\mid u),\quad V=AC,\quad r=y-Am .
\]
These conditional moments refer to the fitted KDE. Applying Tweedie's formula with and without the observation \citep{efron2011,aecsf2026} gives
\begin{equation}
 \ell_*(u,t)=\nabla_u\log p(y\mid u)
 =\frac{\mu_t}{\sigma_t^2}d_*,\qquad
 d_*=\E[Z\mid u,y]-m .
 \label{eq:exact}
\end{equation}
Indeed, the conditional and unconditional scores of $X_t$ share the term $-u/\sigma_t^2$, which cancels on subtraction. Both means are evaluated by Gaussian conditioning (Appendix~\ref{app:sampler}). We call the sampler that uses this score D0; its discretization and finite output size can still affect the result.

For the Gaussian corruption above, $\nabla_u(Am)=\mu_t C/\sigma_t^2$. We implement four approximate guides of the form $\ell=(\mu_t/\sigma_t^2)d$, with
\begin{equation}
\begin{aligned}
 d_{\rm DPS}&=\frac{\zeta C r/R}{\max\{|r|/\sqrt R,10^{-12}\}},&
 d_{\rm DPSG}&=\zeta C r/R,\\
 d_{\Pi\rm GDM}&=C r/(R+\rho_t^2),&
 d_{\rm MMPS}&=C r/(R+V),\qquad
 \rho_t^2=\frac{\sigma_t^2}{\mu_t^2+\sigma_t^2}.
\end{aligned}\label{eq:guides}
\end{equation}
Our DPS implementation adapts the residual normalization of \citet{chung2023dps} to a whitened residual, with a small floor in the denominator. DPSG applies a fixed gain to $\nabla_u\log \varphi_1(y;Am,R)$; at $\zeta=1$ this is the $\sigma$-DPS score of \citet{burns2026}. For \PiG{} \citep{song2023pigdm} we use the isotropic conditional variance obtained from a standard normal prior under this schedule \citep[Sec.~5]{boys2024tmpd}. The MMPS correction \citep{rozet2024mmps} here coincides with the full-covariance version of Tweedie moment projected diffusions (TMPD) \citep{boys2024tmpd}; it uses the conditional variance $V$ but omits its derivative. At fixed $(t,u)$ all four updates lie in the span of $C$, although their reverse trajectories may differ.

A fifth guide, following the damping choice of \citet{bao2024ensf}, uses $(1-t)A\tr(y-Au)/R$ directly as the score correction. Because it runs in the common sampler, we call this implementation EnSF-style. The sixth method adapts twisted sequential Monte Carlo (SMC) \citep{wu2023tds}: it uses MMPS proposals and adjusts particle weights by ratios of transition and likelihood terms. The stochastic ensemble Kalman filter (EnKF) provides a direct analysis baseline \citep{burgers1998}. Only DPS and DPSG include a free gain $\zeta$, which is tuned per setting on the development data; \PiG{}, the EnSF-style correction, MMPS and SMC use fixed formulas without per-setting gain search. Appendix~\ref{app:sampler} specifies all updates and their tuning.

\subsection{Posterior discrepancy and analysis score}\label{sec:scores}
All scores are computed in climatological coordinates. Let $Q$ be the empirical distribution of 1,024 outputs, and let $P$ be an independent sample of the same size from \eqref{eq:posterior}, also viewed as an empirical distribution. We use the energy statistic \citep{szekely2013}
\begin{equation}
 D(Q,P)=2\E\|U-V'\|-\E\|U-U'\|-\E\|V'-V''\|,
 \label{eq:ed}
\end{equation}
where $U,U'$ are drawn independently from $Q$ and $V',V''$ independently from $P$, the two pairs being independent. Diagonal terms are included and no square root is taken. For each case let $b_D$ be the mean of $D$ over 16 independent pairs of direct posterior samples of size 1,024; we report $\Dn(Q)=D(Q,P)/b_D$. A separate direct sample $P'$ indicates the sampling variability of this comparison. A value near one thus indicates the sampling scale but does not establish equivalence. The empirical Wasserstein distance $W_1$, computed by optimal assignment with Euclidean cost, is normalized in the same way.

We also compute the continuous ranked probability score (CRPS) against the simulated state at the analysis time \citep{gneiting2007}. For coordinate $j$ with true value $a_j$, the score is $\E|U_j-a_j|-\tfrac12\E|U_j-U'_j|$, with smaller values preferred. We average first over coordinates and then over cases. The CRPS thus measures marginal accuracy at the current time; it does not test a subsequent forecast.

\subsection{Paired summaries}\label{sec:paired}
A setting consists of a forecast group, a measured coordinate and a value of $\theta$. For each distance $M$ we report the median over the 64 forecasts in a setting. To compare two methods or strengths $a$ and $b$ on the same forecasts, we also report
\begin{equation}
 T(M;a,b)=\exp\left\{\operatorname{median}_{i=1}^{64}
       \log\frac{M_{i,a}}{M_{i,b}}\right\}.
 \label{eq:ratio}
\end{equation}
All distances entering these within-forecast ratios are positive. When two methods are compared in a case, $b_D$ cancels from the ratio of normalized distances; when two strengths are compared, both the posterior and its sampling scale change.

For interval estimates, the 300 candidate times of each evaluation run are divided into 30 disjoint blocks of ten. Within each run we draw 30 blocks with replacement, retaining empty blocks in the sampling frame and keeping paired outcomes together. The selected cases from the two runs are pooled, and \eqref{eq:ratio} is recomputed in each of 10,000 replicates. The 2.5th and 97.5th percentiles serve as pointwise intervals. They describe variation within the two runs and are not adjusted for multiple comparisons. Two runs provide little information about variation across new trajectories.

\section{Posterior sampling across forecast distributions}\label{sec:results}
\subsection{Typical distances and large discrepancies}\label{sec:typical}
\begin{figure}[tp]\centering
\includegraphics[width=\linewidth]{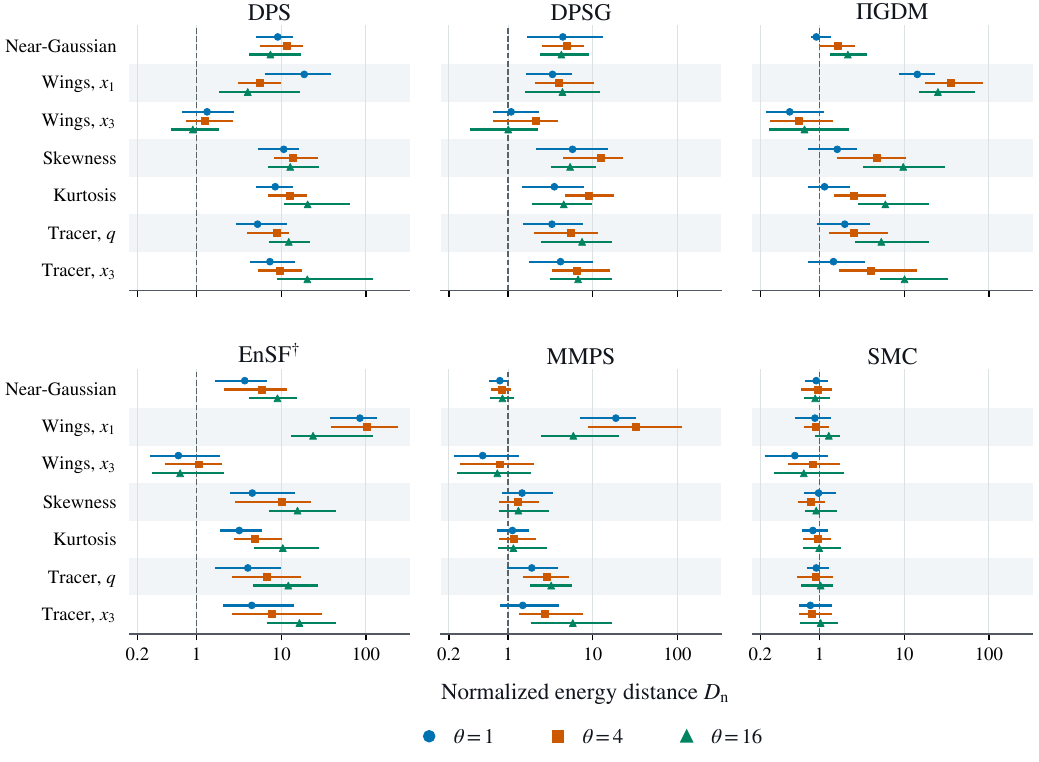}
\caption{Normalized energy distance to the reference posterior. Symbols give the median over 64 forecasts, and segments extend from the first to the third quartile. All panels share the same logarithmic scale. The dashed line marks the mean distance between independent reference samples after normalization.}\label{fig:compare}
\end{figure}

Figure~\ref{fig:compare} shows the middle half of the distances in each setting, and Table~\ref{tab:main} adds three controls. Independent posterior samples $P'$ give medians from 0.45 to 0.96, and the sampler D0 gives medians from 0.58 to 1.00. The stochastic EnKF gives values from 1.03 to 1.24 for near-Gaussian forecasts, but its median exceeds 10 in every setting selected for skewness, kurtosis or tracer concentration.

Among the six diffusion methods, SMC gives the lowest median $\Dn$ in 15 of the 21 settings: all settings with skewness, kurtosis and tracer forecasts, and the three analyses of two-wing forecasts that measure $x_1$. MMPS gives the lowest median in the three near-Gaussian settings. Of the remaining three minima, two belong to \PiG{} and one to the EnSF-style correction. Normalized $W_1$ selects the same methods in all 21 settings, and the unnormalized $D$ and $W_1$ each agree with $\Dn$ in 19 settings. All comparisons use unrounded values. Counting minima gives the same weight to close and to widely separated results.

\begin{table}[tp]\centering\small\renewcommand{\arraystretch}{1.09}\setlength{\tabcolsep}{3pt}
\caption{Median normalized energy distance $\Dn$ over the 64 analyses in each row. $P'$ denotes independent direct draws, and D0 uses the exact likelihood score. The dagger marks the EnSF-style correction in the common sampler.}\label{tab:main}
\setlength{\tabcolsep}{2.5pt}
\begin{tabular*}{\linewidth}{@{\extracolsep{\fill}}lrrrrrrrrrr@{}}
\toprule
\grouphead & $\theta$ & $P'$ & D0 & DPS & DPSG & \PiG & EnSF$^\dagger$ & MMPS & SMC & EnKF\\
\midrule
\gname{1} & 1 & 0.75 & 0.85 & 9.09 & 4.43 & 0.92 & 3.70 & 0.80 & 0.91 & 1.03 \\
 & 4 & 0.92 & 0.82 & 11.76 & 4.97 & 1.65 & 5.93 & 0.84 & 0.97 & 1.24 \\
 & 16 & 0.87 & 0.94 & 7.44 & 4.26 & 2.16 & 9.01 & 0.86 & 0.89 & 1.24 \\
\addlinespace[2.8pt]
\gname{2} & 1 & 0.92 & 0.73 & 18.68 & 3.35 & 14.27 & 84.90 & 18.73 & 0.88 & 216.3 \\
 & 4 & 0.86 & 0.87 & 5.61 & 3.99 & 35.11 & 102.4 & 32.24 & 0.90 & 584.9 \\
 & 16 & 0.93 & 1.00 & 4.02 & 4.39 & 24.98 & 23.72 & 5.90 & 1.29 & 440.2 \\
\addlinespace[2.8pt]
\gname{3} & 1 & 0.45 & 0.66 & 1.33 & 1.09 & 0.44 & 0.61 & 0.50 & 0.51 & 2.36 \\
 & 4 & 0.60 & 0.58 & 1.24 & 2.14 & 0.56 & 1.05 & 0.79 & 0.83 & 3.16 \\
 & 16 & 0.69 & 0.73 & 0.90 & 1.00 & 0.66 & 0.64 & 0.75 & 0.65 & 4.82 \\
\addlinespace[2.8pt]
\gname{4} & 1 & 0.81 & 0.83 & 10.69 & 5.77 & 1.62 & 4.55 & 1.46 & 0.97 & 17.87 \\
 & 4 & 0.76 & 0.88 & 13.77 & 12.32 & 4.75 & 10.05 & 1.30 & 0.79 & 26.65 \\
 & 16 & 0.85 & 0.94 & 12.76 & 5.40 & 9.72 & 15.57 & 1.32 & 0.91 & 37.97 \\
\addlinespace[2.8pt]
\gname{5} & 1 & 0.73 & 0.85 & 8.48 & 3.52 & 1.14 & 3.19 & 1.13 & 0.83 & 10.65 \\
 & 4 & 0.96 & 0.86 & 12.67 & 8.93 & 2.57 & 4.90 & 1.17 & 0.95 & 16.30 \\
 & 16 & 0.74 & 0.85 & 20.49 & 4.54 & 5.99 & 10.43 & 1.15 & 0.99 & 22.13 \\
\addlinespace[2.8pt]
\gname{6} & 1 & 0.82 & 0.88 & 5.25 & 3.29 & 1.99 & 4.03 & 1.91 & 0.91 & 25.40 \\
 & 4 & 0.71 & 0.86 & 8.83 & 5.45 & 2.57 & 6.82 & 2.88 & 0.91 & 41.06 \\
 & 16 & 0.93 & 0.87 & 12.26 & 7.48 & 5.36 & 12.10 & 3.23 & 1.03 & 40.52 \\
\addlinespace[2.8pt]
\gname{7} & 1 & 0.80 & 0.79 & 7.34 & 4.16 & 1.46 & 4.48 & 1.49 & 0.78 & 21.27 \\
 & 4 & 0.82 & 0.82 & 9.57 & 6.44 & 4.08 & 7.77 & 2.69 & 0.82 & 36.18 \\
 & 16 & 0.78 & 0.76 & 20.34 & 6.71 & 10.09 & 16.38 & 5.82 & 1.03 & 51.60 \\
\bottomrule
\end{tabular*}
\end{table}

Table~\ref{tab:high} counts distances above ten times the reference scale. This descriptive cutoff exposes large departures that a median can conceal. MMPS, for example, has a median below 1.5 in all six skewness and kurtosis settings, yet exceeds 10 in 11 and 6 cases in the two groups, respectively. Across the 1,344 cases SMC exceeds 10 twice, and a direct sample $P'$ crosses the threshold once. The counts include repeated uses of each forecast and carry no nominal error probability.

\begin{table}[tp]\centering\small\renewcommand{\arraystretch}{1.09}\setlength{\tabcolsep}{3pt}
\caption{Number of cases with $\Dn>10$ out of 192 in each row (64 forecasts at three strengths). The two wing rows, and likewise the two tracer rows, reuse one set of forecasts.}\label{tab:high}
\begin{tabular*}{\linewidth}{@{\extracolsep{\fill}}lrrrrrrrrr@{}}
\toprule
\grouphead & $P'$ & D0 & DPS & DPSG & \PiG & EnSF$^\dagger$ & MMPS & SMC & EnKF\\
\midrule
\gname{1} & 0 & 0 & 89 & 47 & 7 & 58 & 0 & 0 & 3 \\
\gname{2} & 0 & 0 & 76 & 39 & 158 & 172 & 116 & 0 & 192 \\
\gname{3} & 1 & 3 & 3 & 10 & 1 & 4 & 3 & 0 & 44 \\
\gname{4} & 0 & 0 & 116 & 74 & 53 & 91 & 11 & 1 & 133 \\
\gname{5} & 0 & 0 & 116 & 56 & 38 & 59 & 6 & 0 & 114 \\
\gname{6} & 0 & 0 & 79 & 56 & 40 & 75 & 18 & 0 & 168 \\
\gname{7} & 0 & 0 & 103 & 63 & 59 & 84 & 41 & 1 & 184 \\
\bottomrule
\end{tabular*}
\end{table}

\subsection{Near-Gaussian forecasts}\label{sec:gauss}
In increasing order of $\theta$, the MMPS medians are 0.80, 0.84 and 0.86. The corresponding paired ratios of MMPS to SMC are 0.89, 0.93 and 0.80, with block intervals $[0.68,1.05]$, $[0.75,1.11]$ and $[0.72,1.12]$, so the differences are small relative to the variability of paired outcomes. The median rises from 0.92 to 2.16 for \PiG{} and from 3.70 to 9.01 for the EnSF-style correction. Even these relatively symmetric forecasts thus distinguish the implementations.

DPSG gives a smaller median than DPS at all three strengths here, and also in all 12 skewness, kurtosis and tracer settings. Away from the numerical floor in \eqref{eq:guides}, DPS uses only the sign of the scalar residual, whereas DPSG retains its magnitude. Since the two gains were selected separately on development data, the comparison includes the effects of tuning.

\subsection{Forecasts selected for skewness and kurtosis}\label{sec:skew}
In both groups the contrast between \PiG{} and MMPS changes with strength. At $\theta=1$, \PiG{} has the larger distance in 31 of 64 skewness cases and 33 of 64 kurtosis cases, with paired ratios of 0.92 and 1.02, respectively. At $\theta=4$ the counts rise to 54 and 55 and the ratios to 2.76 and 1.89. At $\theta=16$ the counts reach 61 in each group, and the paired ratios are 5.28 $[3.35,9.36]$ and 5.44 $[3.78,6.64]$. Computed separately for the two runs, these ratios are 4.94 and 6.10 for skewness and 5.62 and 5.44 for kurtosis.

Within each group we also examined the Spearman correlation between $\Dn$ and the feature used for selection. Across six methods and three strengths, the 18 correlations range from $-0.24$ to 0.31 for absolute skewness and from $-0.32$ to 0.06 for excess kurtosis. Within these restricted ranges, the ranks of the selection statistic are at most modestly associated with the ranks of the discrepancy.

\subsection{A positive tracer}\label{sec:tracer}
\begin{figure}[!htbp]\centering
\includegraphics[width=.95\linewidth]{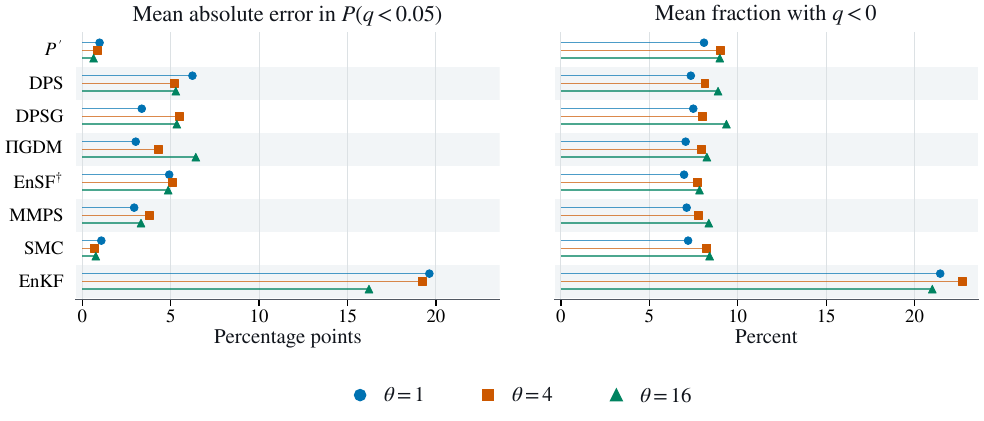}
\caption{Tracer forecasts updated with a measurement of $q$. Left: mean absolute error, relative to the fitted posterior, in the estimated probability of $q<0.05$. Right: mean percentage of negative samples. Each point averages 64 cases.}\label{fig:tracer}
\end{figure}

In the tracer group the MMPS median grows from 1.91 to 3.23 when $q$ is measured and from 1.49 to 5.82 when $x_3$ is measured, while SMC has medians between 0.78 and 1.03 in all six settings. To examine the concentration near zero, we integrate each Gaussian component in \eqref{eq:posterior} up to $q=0.05$ in physical units and compare the resulting probability with the sample fraction (Fig.~\ref{fig:tracer}).

For direct measurements of $q$ at $\theta=16$, the mean fraction below 0.05 for \PiG{} is 50.50\%, close to the analytic mean of 50.41\%, because individual errors of opposite sign cancel. The mean absolute difference is 6.42 percentage points for \PiG{}, compared with 3.32 for MMPS, 0.77 for SMC, 0.64 for $P'$ and 16.21 for EnKF.

By \eqref{eq:tracer} the simulated tracer stays positive, yet Gaussian smoothing assigns nonzero probability to negative values. At the same strength the mean posterior probability of $q<0$ is 9.20\%, compared with sample fractions of 8.41\% for SMC and 21.00\% for EnKF. A sampler that reproduces the kernel posterior will also reproduce its support error.

\subsection{Two separated wings}\label{sec:wings}
The two-wing forecasts produce the widest range of MMPS medians. At $\theta=4$, for example, the median is 32.24 when $x_1$ is measured and 0.79 when $x_3$ is measured; the corresponding SMC values are 0.90 and 0.83. In the first case, replacing the two empirical MMPS wing probabilities by the analytic posterior probabilities, while retaining the samples within each wing, reduces the median to 1.04. Appendix~\ref{app:wings} examines this diagnostic. The example shows why the shape of the forecast alone cannot determine how difficult its posterior is to sample.

\subsection{Sensitivity to the signal-to-noise ratio}\label{sec:strength}
\begin{figure}[!htbp]\centering
\includegraphics[width=\linewidth]{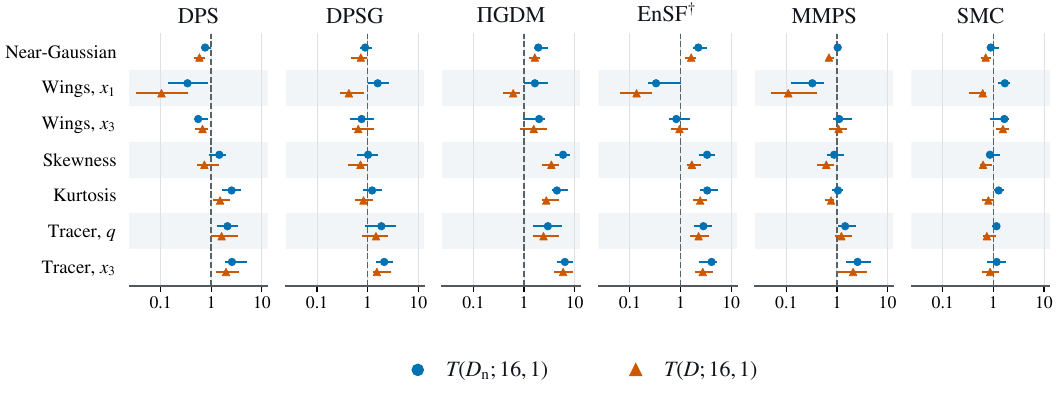}
\caption{Paired ratios $T(M;16,1)$ for the normalized and original energy distances, on a logarithmic scale. Segments give the pointwise block intervals of Section~\ref{sec:paired}. Values to the right of the dashed line indicate a larger distance at $\theta=16$.}\label{fig:strength}
\end{figure}

Figure~\ref{fig:strength} compares the strongest and weakest measurements on the same forecasts. For \PiG{} in the skewness and kurtosis groups, the paired ratios for $\Dn$ are 5.88 and 4.45; the ratios for $D$ are smaller, 3.45 and 2.74, but still above one. For SMC with direct tracer measurements, the ratios for $\Dn$ and $D$ are 1.15 and 0.75, respectively, and both intervals cover one. A change relative to the sampling scale can therefore differ in sign from the change on the original scale. The ratios compare implementations at their selected gains, which can also vary with $\theta$.

\subsection{Scores against the simulated state}\label{sec:truth}
Table~\ref{tab:crps} reports the mean of the original CRPS values, so cases with a small reference score enter with the same weight as the others. The values are meant for comparing methods within a row, since the groups differ in forecast spread and, for the tracer, in state dimension.

\begin{table}[tp]\centering\small\renewcommand{\arraystretch}{1.09}\setlength{\tabcolsep}{3pt}
\caption{Mean analysis CRPS in climatological units. Within each row all methods are scored against the same 64 simulated states. $P'$ is an independent draw of 1,024 samples from the fitted posterior.}\label{tab:crps}
\setlength{\tabcolsep}{2.1pt}
\begin{tabular*}{\linewidth}{@{\extracolsep{\fill}}lrccccccccc@{}}
\toprule
\grouphead & $\theta$ & $P'$ & D0 & DPS & DPSG & \PiG & EnSF$^\dagger$ & MMPS & SMC & EnKF\\
\midrule
\gname{1} & 1 & 0.0477 & 0.0477 & 0.0477 & 0.0507 & 0.0473 & 0.0465 & 0.0476 & 0.0475 & 0.0483 \\
 & 4 & 0.0420 & 0.0417 & 0.0439 & 0.0417 & 0.0415 & 0.0413 & 0.0421 & 0.0421 & 0.0422 \\
 & 16 & 0.0369 & 0.0371 & 0.0385 & 0.0380 & 0.0368 & 0.0364 & 0.0370 & 0.0370 & 0.0367 \\
\addlinespace[2.8pt]
\gname{2} & 1 & 0.2460 & 0.2451 & 0.2811 & 0.2551 & 0.2436 & 0.2581 & 0.2461 & 0.2481 & 0.3253 \\
 & 4 & 0.0783 & 0.0771 & 0.0780 & 0.0722 & 0.1020 & 0.1290 & 0.1076 & 0.0783 & 0.2126 \\
 & 16 & 0.0566 & 0.0562 & 0.0575 & 0.0586 & 0.0651 & 0.0711 & 0.0592 & 0.0569 & 0.1296 \\
\addlinespace[2.8pt]
\gname{3} & 1 & 0.3765 & 0.3747 & 0.3734 & 0.3756 & 0.3781 & 0.3729 & 0.3726 & 0.3746 & 0.3820 \\
 & 4 & 0.3626 & 0.3670 & 0.3619 & 0.3583 & 0.3620 & 0.3634 & 0.3656 & 0.3599 & 0.3705 \\
 & 16 & 0.3531 & 0.3545 & 0.3606 & 0.3520 & 0.3543 & 0.3561 & 0.3497 & 0.3543 & 0.3655 \\
\addlinespace[2.8pt]
\gname{4} & 1 & 0.1446 & 0.1441 & 0.1600 & 0.1474 & 0.1466 & 0.1534 & 0.1462 & 0.1444 & 0.1594 \\
 & 4 & 0.1158 & 0.1172 & 0.1251 & 0.1180 & 0.1169 & 0.1178 & 0.1146 & 0.1177 & 0.1244 \\
 & 16 & 0.0912 & 0.0916 & 0.0953 & 0.0994 & 0.0938 & 0.0947 & 0.0896 & 0.0918 & 0.1017 \\
\addlinespace[2.8pt]
\gname{5} & 1 & 0.1266 & 0.1282 & 0.1396 & 0.1357 & 0.1282 & 0.1242 & 0.1302 & 0.1284 & 0.1441 \\
 & 4 & 0.1062 & 0.1067 & 0.1115 & 0.1105 & 0.1092 & 0.1069 & 0.1100 & 0.1069 & 0.1270 \\
 & 16 & 0.0881 & 0.0881 & 0.1015 & 0.0904 & 0.0932 & 0.0900 & 0.0920 & 0.0885 & 0.1114 \\
\addlinespace[2.8pt]
\gname{6} & 1 & 0.3781 & 0.3803 & 0.3826 & 0.3832 & 0.3807 & 0.3835 & 0.3823 & 0.3763 & 0.4120 \\
 & 4 & 0.3366 & 0.3357 & 0.3407 & 0.3382 & 0.3374 & 0.3388 & 0.3436 & 0.3350 & 0.3787 \\
 & 16 & 0.3039 & 0.3091 & 0.3074 & 0.3164 & 0.3179 & 0.3188 & 0.3151 & 0.3090 & 0.3485 \\
\addlinespace[2.8pt]
\gname{7} & 1 & 0.3474 & 0.3485 & 0.3634 & 0.3548 & 0.3456 & 0.3578 & 0.3482 & 0.3418 & 0.3908 \\
 & 4 & 0.3048 & 0.3069 & 0.3131 & 0.3125 & 0.3098 & 0.3170 & 0.3093 & 0.3079 & 0.3515 \\
 & 16 & 0.2769 & 0.2775 & 0.3091 & 0.3016 & 0.2886 & 0.2912 & 0.2802 & 0.2798 & 0.3288 \\
\bottomrule
\end{tabular*}
\end{table}

In eight of the 21 settings, the method with the lowest median $\Dn$ among the six also has the lowest mean CRPS, and each of the six attains the lowest mean CRPS at least once. In the near-Gaussian group the EnSF-style correction has the lowest mean CRPS at all three strengths. At $\theta=16$ it scores 0.0364 against 0.0370 for MMPS, although its median $\Dn$ is 9.01 against 0.86. The two criteria differ in both target and summary statistic: CRPS averages marginal predictions against a single realization, whereas the energy distance compares joint distributions with the fitted model.

The two evaluation runs often select different minima. Computed separately for each run, the minima agree across runs in 17 settings for median $\Dn$ but in only five for mean CRPS. Some differences lie below the displayed precision; in the kurtosis group at $\theta=4$, for example, the mean CRPS values of the EnSF-style correction and SMC are 0.106872 and 0.106934.

\section{Likelihood approximations at common diffusion states}\label{sec:local}
The final discrepancies combine the effect of an approximate likelihood with that of the sequence of states a sampler visits. To examine the first effect, we evaluate the four displacements in \eqref{eq:guides} at identical inputs. The comparison is restricted to corrections along $C$: the EnSF-style correction uses $A\tr$ instead, and SMC also changes particle weights.

For each case we draw 32 clean states from the posterior \eqref{eq:posterior} and perturb them according to the forward diffusion, with independent Gaussian noise at each time in $\mathcal T=\{0.20,0.35,0.50,0.65,0.80\}$. This gives 215,040 noisy states in total. Denoting such a state by $u_{it}$, we compute for guide $g$ the case average in snapshot coordinates
\begin{equation}
 L_g=\frac{1}{32|\mathcal T|}\sum_{t\in\mathcal T}\sum_{i=1}^{32}
 \bigl\|d_g(u_{it},t)-d_*(u_{it},t)\bigr\|^2 .
 \label{eq:loss}
\end{equation}
The average weights each diffusion time equally and omits the score factor $\mu_t/\sigma_t^2$ in \eqref{eq:exact}. At each time the noisy states follow the perturbed reference posterior, so they need not be typical of a given reverse sampler.

For \PiG{} and MMPS let $G_\Pi$ and $G_m$ denote the respective multipliers of $Cr$ in \eqref{eq:guides}. Their relative difference is
\begin{equation}
 \frac{G_\Pi-G_m}{G_m}=\frac{V-\rho_t^2}{R+\rho_t^2}.
 \label{eq:gain}
\end{equation}
The variance $\rho_t^2$ depends only on time, whereas $V$ also varies with the forecast and with $u$. For fixed $t,u$, the same variance mismatch therefore has a larger relative effect at smaller $R$. Taking the median absolute relative difference first over the 160 states and then over forecasts gives 0.111 and 0.122 in the skewness and kurtosis groups at $\theta=1$, rising to 0.338 and 0.337 at $\theta=16$. The corresponding median losses at $\theta=16$ are 0.1170 and 0.0914 for \PiG{}, compared with 0.0233 and 0.0187 for MMPS. Even with the exact $V$, however, the conditional mean can depart from the linear regression used by MMPS (Appendix~\ref{app:reg}).

\begin{figure}[!htbp]\centering
\includegraphics[width=\linewidth]{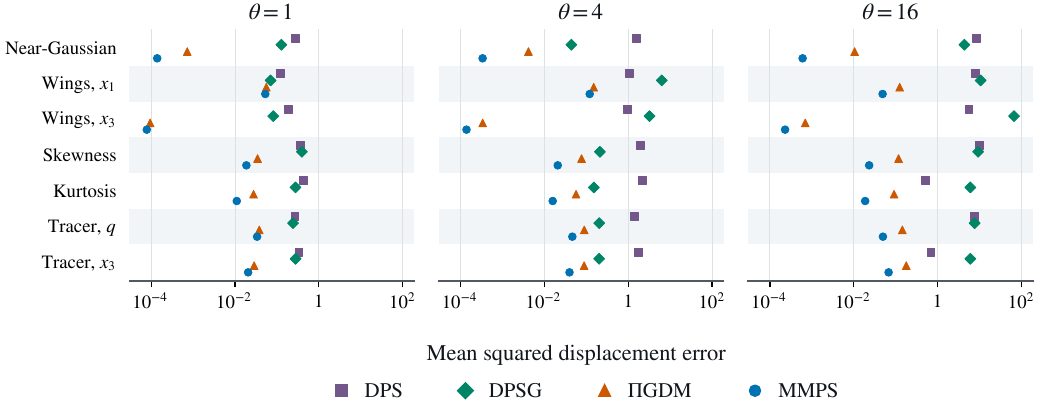}
\caption{Median of the mean squared displacement error $L_g$ over 64 forecasts. Each method is evaluated at the same 160 states per case. The horizontal scale is logarithmic.}\label{fig:local}
\end{figure}

MMPS has the lowest median $L_g$ in all 21 settings (Fig.~\ref{fig:local}). Among the same four methods, it has the lowest median $\Dn$ at the end of sampling in 13 settings, against five for \PiG{}, two for DPSG and one for DPS. In two-wing forecasts with $x_1$ measured at $\theta=4$, for instance, DPSG has a larger $L_g$ than MMPS in all 64 cases yet a smaller final $\Dn$ in 54. The error at common reference states thus accounts for only part of the final discrepancy.

\section{Discussion}\label{sec:discussion}
Three comparisons illustrate how the forecast distribution enters a single analysis. For near-Gaussian forecasts, MMPS and SMC both give distances close to the reference sampling scale. For forecasts selected by skewness or kurtosis, the gap between the isotropic variance approximation and moment matching widens as the observation noise decreases. For the positive tracer, a substantial part of the reference distribution itself lies outside the physical range, and greater sampling accuracy alone would leave this discrepancy in place.

SMC uses the same moment approximation as MMPS in its proposals but also corrects particle weights. Its median normalized distance stays between 0.51 and 1.29 across the 21 settings, including forecasts for which unweighted MMPS draws give large errors. This difference is consistent with a useful role for weighting. The two algorithms, however, also differ in resampling, in the dependence among particles and in the last step, and these experiments do not isolate those contributions. The method with the lowest mean analysis CRPS frequently differs between the two evaluation runs.

Three features of the experiment limit its practical interpretation. First, the forecast ensembles are large for this dimension; with fewer particles, estimating the conditional covariance, and even identifying both wings, can become unstable. Second, the fitted prior and observation model permit direct posterior sampling. This makes a precise comparison possible, but it also leaves no computational reason to use 512 diffusion steps. In our GPU runs, twisted SMC takes a paired median of 2.76 times the wall-clock time of MMPS despite using the same number of denoising evaluations per particle (Appendix~\ref{app:sampler}), and within-batch resampling can introduce duplicates, so equal output counts imply neither equal cost nor equal numbers of independent samples. Third, each selected time contributes only one measurement per direction and strength. Assessing transfer to filtering and forecasting would require further experiments with repeated measurements, new trajectories and independently cycled analyses.

\appendix
\section{Implementation details}\label{app:sampler}
\subsection{Initialization and numerical checks}
The initial Gaussian law in the SDA code cited in Section~\ref{sec:dyn} has mean $(0,0,25)$, variances $(64,81,75)$ and a single nonzero off-diagonal covariance, $\Cov(x_1,x_2)=50$. The tracer starts at 0.1. In a preliminary simulation the default parameters gave $\Pr(q<0.05)=0.411$ and $\Pr(q>0.5)=0.218$, meeting the targets of $[0.35,0.65]$ and at least 0.15, respectively. A pool of $2^{20}$ initial states per model is prepared by integrating for 1,024 steps, and each simulated truth has a separate spin-up of the same length. Forecasts from the reference filter are collected after a further 800 model steps.

On 50 development times per history we compare direct posterior draws based on forecasts from $2^{20}$ and $2^{21}$ particles. With a bandwidth multiplier of 0.25, the median distances, normalized by the sampling scale of the smaller run, range from 0.60 to 1.03 across histories. Comparing the KDE posterior with the particle filter analysis at the scheduled observation gives medians above 1.5 in three histories at 0.25; reducing the multiplier to 0.1 gives medians from 0.78 to 1.24. Because these checks use the historical observation, they do not validate every new observation in \eqref{eq:obs}. For D0, the development median at 256 steps reaches 1.28 in the near-Gaussian setting at $\theta=1$, above the chosen threshold of 1.2. With 512 steps all 21 medians lie between 0.32 and 1.17.

\subsection{Denoising and reverse sampling}
For the SDA cosine schedule \citep{rozet2023sda} we set $\delta=10^{-3}$, $\mu_t=\cos^2(t\arccos\sqrt\delta)$ and $\sigma_t^2=1-\mu_t^2+\delta^2$. At $X_t=u$ abbreviate $\tau^2=\mu_t^2h^2+\sigma_t^2$. The denoising distribution is then a Gaussian mixture with
\begin{equation}
 \beta_i\propto\varphi_{d_z}(u;\mu_t z_i,\tau^2 I),\quad
 a_i=\frac{\sigma_t^2z_i+\mu_th^2u}{\tau^2},\quad
 P_t=\frac{\sigma_t^2h^2}{\tau^2}I,
\end{equation}
where the $\beta_i$ are normalized to sum to one. Its mean is $m=\sum_i\beta_i a_i$, and $C=[P_t+\sum_i\beta_i(a_i-m)(a_i-m)\tr]A\tr$. Applying \eqref{eq:posterior} with centers $a_i$, kernel variance $(P_t)_{11}$ and initial weights $\beta_i$ gives $\E[Z\mid u,y]$.

Since $\mu_1=\delta>0$, the standard normal initialization only approximates the terminal noisy law. We use the stochastic case ($\eta=1$) of the generalized DDIM update \citep{song2021ddim}. For a step from $t$ to $s=t-1/512$, set $\widehat\epsilon=(u-\mu_t m)/\sigma_t-\sigma_t\ell$ and $\widehat z=(u-\sigma_t\widehat\epsilon)/\mu_t$. For $s>0$,
\[
 v_{ts}=\frac{\sigma_s^2}{\sigma_t^2}\left(1-\frac{\mu_t^2}{\mu_s^2}\right),\qquad
 X_s=\mu_s\widehat z+\sqrt{\sigma_s^2-v_{ts}}\,\widehat\epsilon+\sqrt{v_{ts}}\,\xi',
 \quad \xi'\sim\N(0,I),
\]
and at the last step we return $\widehat z$.

For SMC we use the weight recursion of \citet[Eq.~(11)]{wu2023tds} with the moment-matched likelihood as twisting function, as suggested by \citet[Sec.~5]{boys2024tmpd}, and run 16 independent batches of 64 particles. Write $H_t(u)=\varphi_1(y;Am,R+V)$, and let $K_0$ and $K_m$ denote the unguided and MMPS transition densities, respectively. Initial weights are proportional to $H_1$. For proposals $u'$ drawn from $K_m$, the weights are multiplied by $K_0(u'|u)H_s(u')/[K_m(u'|u)H_t(u)]$, and systematic resampling is triggered when the effective sample size falls below 32. At the last step we use the unguided mean $m$ and multiply the weights by $\varphi_1(y;Am,R)/H_t(u)$. Each batch is then resampled to 64 outputs, so duplicates are possible.

For EnKF we add independent $\N(0,h^2 I)$ noise to every center. With $\widehat P$ the sample covariance of the perturbed centers (divisor $K-1$), each perturbed member $z$ is updated to $z+\widehat P A\tr(A\widehat P A\tr+R)^{-1}(y+\epsilon'-Az)$ with fresh $\epsilon'\sim\N(0,R)$. We then subsample 1,024 of the 10,000 updated members without replacement.

Both MMPS and SMC execute 512 denoising evaluations per output particle (524,288 particle-step evaluations per case). Across the 1,344 evaluation cases on GPU, the median wall-clock time per case is 5.22 to 5.43~s for the five single-chain approximate guides (5.38~s for MMPS, interquartile range 4.96 to 5.62~s), 10.11~s for D0 (paired median 1.92 times MMPS), 14.46~s for SMC (paired median 2.76 times MMPS, interquartile range 2.49 to 3.01), and 0.17~s for EnKF. The additional wall-clock time of SMC in this implementation reflects per-step weight updates, resampling checks and host synchronization rather than an optimized lower bound.

\subsection{Parameter selection and provenance}\label{app:tuning}
The gain $\zeta$ is searched over $\{0.1,0.3,1,3,10,30\}$ for DPS and $\{0.03,0.1,0.3,1,3\}$ for DPSG, separately in each setting. Among gains with at most 1\% invalid outputs on average, we choose the one with the lowest median $\Dn$ over the eight development cases. An output is invalid if it is nonfinite or if any snapshot coordinate exceeds 100 in absolute value; all evaluation outputs pass this check. DPS uses 1 throughout, with two exceptions at $\theta=16$: the kurtosis group and the tracer group observing $x_3$ both use 0.3. In increasing order of strength, the DPSG gains are $(1,1,0.3)$ for the two-wing $x_1$ group, $(1,1,1)$ for the two-wing $x_3$ group and $(1,0.3,0.3)$ elsewhere. This tuning relies on posterior references and on knowledge of the group.

Exploratory runs informed the near-Gaussian selection criteria and a threshold used in pre-specified checks for wing and tracer probabilities, requiring an empirical error against $P$ to exceed both 0.03 and twice the mean absolute difference across 16 pairs of independent reference samples (this floor applies even when all 16 pairs agree within each pair). An earlier comparison also shared 20 of the 320 evaluation forecasts (8 near-Gaussian and 12 two-wing), accounting for 96 of the 1,344 present cases. Removing them leaves 52 pairs of two-wing cases at each strength, whose MMPS ratios $T(\Dn;x_1,x_3)$ are 28.03, 36.36 and 9.19 in increasing order of $\theta$.

Before conducting the post hoc diagnostics---including wing reweighting, direct mixture updates and common-state displacement comparisons---we evaluated six pre-specified protocol checks on the pooled evaluation runs. Two checks met their criteria: (i)~near-Gaussian control (both MMPS and SMC median $\Dn\le1.5$ at all strengths) and (ii)~EnKF versus SMC (EnKF median $\Dn\le1.5$ on near-Gaussian forecasts, yet larger paired $\Dn$ than SMC on two-wing $x_1$ and tracer $q$ at $\theta\in\{4,16\}$). Three composite checks were inconclusive: (iii)~wing-mass error, which required MMPS empirical wing error against $P$ to exceed the threshold above in at least half the cases at both $\theta=4$ and $\theta=16$ (observed counts were 46 and 21 of 64, whereas Section~\ref{sec:weights} uses analytic probabilities); (iv)~tracer near-zero mass error, where MMPS likewise fell below half the cases at $\theta=16$ (27 of 64) despite lower error for SMC than MMPS and higher negative-value excess for EnKF than SMC; and (v)~inter-method spread across $\theta$, where the max-to-min median $\Dn$ ratio rose from $\theta=1$ to $\theta=16$ in four of seven groups while the paired increase check for DPS and EnSF-style did not hold in all groups. Finally, (vi)~an anticipated deterioration of MMPS from $\theta=1$ to $\theta=16$ in the skewness and kurtosis groups was classified as contradicted because the pointwise pair-resampled 95\% intervals for the MMPS $\Dn$ ratio both contained unity ($[0.63,1.40]$ for skewness and $[0.80,1.33]$ for kurtosis). Both intervals still allow some deterioration and do not establish equivalence, while the strong $\theta$-dependence highlighted in Section~\ref{sec:skew} arises instead in the contrast between \PiG{} and MMPS. All six classifications persist after excluding the 20 overlapping forecasts.

Accordingly, the pairwise method comparisons in Section~\ref{sec:results}, the counts above ten reference scales, the within-group rank correlations, the common-state diagnostics in Section~\ref{sec:local}, and the reweighting and direct-mixture controls in Appendix~\ref{app:wings} are exploratory. Their interpretation is conditional on the selected forecasts and on the gain tuning described in this appendix.

\section{A case study of two-wing forecasts}\label{app:wings}
\subsection{Paired analyses}
Reflection maps $(x_1,x_2,x_3)$ to $(-x_1,-x_2,x_3)$. With $x_3$ measured, reflected states have identical likelihoods, whereas measuring $x_1$ generally changes their relative probabilities. For MMPS the normalized energy distance is larger for $x_1$ than for $x_3$ in 60 of 64 pairs at each strength. Write $T_M=T(M;x_1,x_3)$ in \eqref{eq:ratio}. Alongside the block intervals, we give percentile intervals from 10,000 resamples of individual forecast pairs with replacement.

Table~\ref{tab:ratio} separates the effect of the distance scale from the paired observation contrast. At $\theta=16$ the typical ratio of the two reference scales $b_D$ is 0.163. After $x_1$ is observed the posterior often concentrates on one wing, which makes the distance between two direct samples small. The paired contrast is 8.57 on the normalized scale but 1.38 on the original scale, and for unnormalized $W_1$ the interval includes one at this strength. The ratio of normalized discrepancies should therefore be interpreted relative to the sampling variability of each target.

\begin{table}[!htbp]\centering\small\renewcommand{\arraystretch}{1.09}\setlength{\tabcolsep}{3pt}
\caption{MMPS paired ratios for observing $x_1$ versus $x_3$ on two-wing forecasts. Brackets give pointwise 95\% intervals from resampled forecast pairs; the last column gives the temporal block interval for $\Dn$. $D$ and $W_1$ use climatological coordinates without division by a sampling scale.}\label{tab:ratio}
\begin{tabular*}{\linewidth}{@{\extracolsep{\fill}}rcccc@{}}
\toprule
$\theta$ & $T_{\Dn}$ & $T_D$ & $T_{W_1}$ & Block interval\\
\midrule
1  & 32.07 [13.82, 58.28] & 9.76 [7.27, 28.73] & 2.74 [2.36, 4.12] & [13.59, 59.04]\\
4  & 32.02 [21.75, 53.72] & 10.17 [5.63, 16.05] & 2.47 [2.00, 3.40] & [23.16, 53.72]\\
16 & 8.57 [5.11, 21.68] & 1.38 [1.10, 2.68] & 1.19 [0.93, 1.57] & [5.11, 18.61]\\
\bottomrule
\end{tabular*}
\end{table}

The two measurements also differ in information content. With differential entropy $H$ and the model of Section~\ref{sec:kde}, $I(Z;Y)=H(Y)-\tfrac12\log(2\pi eR)$. Numerically integrating the predictive Gaussian mixture on a grid of spacing $\sqrt{R+h^2}/128$ gives median information of 0.753 nats for $x_1$ and 1.416 nats for $x_3$ at $\theta=16$. The pairing holds the forecast and the truth fixed, but the information content and the realized errors change with the coordinate.

\subsection{A diagnostic based on wing probabilities}\label{sec:weights}
For the current simulated state $x^\dagger$, define the opposite wing as $B=\{x_1 x_1^\dagger<0\}$; it can carry appreciable posterior mass. Let $p$ be its analytic probability, obtained by summing Gaussian tail probabilities with the weights in \eqref{eq:posterior}. With $x_1$ observed at $\theta=1,4,16$, the mean values of $p$ are 25.65\%, 4.93\% and 0.08\%, against 29.88\%, 13.10\% and 2.85\% for MMPS. At $\theta=4$ the mean absolute error in wing probability is 8.27 percentage points for MMPS, 0.25 for D0 and 0.32 for SMC. In particular, the presence of samples on the opposite wing does not by itself indicate an error.

We quantify the effect of this discrepancy by a post hoc change of weights. If the MMPS empirical law $\widehat Q$ has particles in both wings, write $\widehat Q_B$ and $\widehat Q_{B^c}$ for its conditional empirical distributions on the two wings. With $\widehat p=\widehat Q(B)$ we compare
\begin{equation}
 \widehat Q=\widehat p\,\widehat Q_B+(1-\widehat p)\widehat Q_{B^c},
 \qquad
 \widehat Q^{\,p}=p\,\widehat Q_B+(1-p)\widehat Q_{B^c}.
 \label{eq:change}
\end{equation}
No particle moves: we retain the original $P$ and $b_D$ and evaluate \eqref{eq:ed} with the new weights. Equivalently, for any $a\in[0,1]$ and distributions $F,G$ with finite first moments, expanding the energy statistic \citep{szekely2013} gives
\begin{equation}
 D(aF+(1-a)G,P)=aD(F,P)+(1-a)D(G,P)-a(1-a)D(F,G).
 \label{eq:identity}
\end{equation}
If $P=pF+(1-p)G$, this reduces to $(a-p)^2D(F,G)$. In the experiment the within-wing empirical laws can also differ from the target, so the reduction need not be positive.

At $\theta=4$ with $x_1$ observed, the distance decreases in 63 of 64 cases and the median falls from 32.24 to 1.04; the median of the individual after-to-before ratios is 0.034. For $x_3$ the median ratio is 0.662 (Table~\ref{tab:weights}). At $\theta=16$ with $x_1$ observed, all 1,024 MMPS particles lie on one wing in five cases, and the original median is 5.51 among the 59 eligible cases and 5.90 over all 64. The diagnostic uses the analytic posterior and changes the sampling variance. It measures the effect of changing the weights of these particular output samples, and it neither supplies a practical estimator of $p$ nor yields an additive attribution of error.

\begin{table}[!htbp]\centering\small\renewcommand{\arraystretch}{1.09}\setlength{\tabcolsep}{3pt}
\caption{Reweighting and direct mixture analyses. The MMPS block includes only the $n$ cases whose samples occupy both wings, and gives the median $\Dn$ before and after \eqref{eq:change}, the median of the individual ratios and the number of decreases. The last three columns give the median $\Dn$ over all 64 forecasts for two Gaussian components split by wing or by the measured coordinate, and for direct KDE sampling.}\label{tab:weights}
\setlength{\tabcolsep}{3.5pt}
\begin{tabular*}{\linewidth}{@{\extracolsep{\fill}}lrrrrrrrrr@{}}
\toprule
& & \multicolumn{5}{c}{MMPS reweighting} & \multicolumn{3}{c}{Direct update}\\
\cmidrule(lr){3-7}\cmidrule(l){8-10}
Obs. & $\theta$ & $n$ & Before & After & Ratio & Lower & Wing & Coordinate & KDE\\
\midrule
$x_1$ & 1 & 64 & 18.73 & 0.75 & 0.035 & 62 & 0.80 & 0.80 & 0.71 \\
 & 4 & 64 & 32.24 & 1.04 & 0.034 & 63 & 1.08 & 1.08 & 0.79 \\
 & 16 & 59 & 5.51 & 1.42 & 0.298 & 55 & 1.11 & 1.11 & 0.88 \\
\midrule
$x_3$ & 1 & 64 & 0.50 & 0.31 & 0.682 & 39 & 0.66 & 71.98 & 0.45 \\
 & 4 & 64 & 0.79 & 0.54 & 0.662 & 44 & 0.94 & 80.86 & 0.46 \\
 & 16 & 64 & 0.75 & 0.36 & 0.620 & 43 & 1.07 & 83.13 & 0.81 \\
\bottomrule
\end{tabular*}
\end{table}

\subsection{Direct Gaussian mixture updates}
Cluster ensemble filters fit a mixture to the forecast and update its components separately \citep{smith2007,gmf}. We compare two deterministic partitions of the forecast: one splits the centers by the sign of $x_1$ for both measurements, and the other splits them at the forecast mean of the measured coordinate. Within each group we fit a Gaussian whose covariance is the center covariance, with divisor equal to the group size, plus $h^2I$. Each Gaussian is conditioned on $y$, and its prior mass is multiplied by its predictive likelihood before normalization. These calculations involve no reverse diffusion, and the direct methods use common random numbers. The direct KDE draws in Table~\ref{tab:weights} are a fresh sample, distinct from $P'$.

With $x_1$ observed the two partitions are nearly the same. With $x_3$ observed, splitting at its mean puts parts of both wings into each Gaussian, and the resulting median $\Dn$ at $\theta=4$ is 80.86, compared with 0.94 for the physical wing split. This control illustrates how a partition that is useful for one measurement may perform poorly for another, and how well a direct update can work when a suitable partition is known. The comparisons in Table~\ref{tab:weights} were developed after inspecting the main results.

\section{Conditional regression at a fixed diffusion state}\label{app:reg}
Ensemble filters often separate the update of the measured variable from the regression of the other variables on it \citep{anderson2003}. Fix $t,u$, suppress the conditioning on $u$, and put $U=AZ$, $a=Am$ and $e=Z-m-C(U-a)/V$. The error in the conditional mean then decomposes as
\begin{equation}
 d_*-d_{\rm MMPS}
 =\frac{C}{V}\left(\E[U\mid y]-a-\frac{V}{V+R}(y-a)\right)
 +\E[e\mid y].
 \label{eq:decomp}
\end{equation}
The scalar in parentheses depends only on the conditional marginal of $U$ and on the observation model. The second term is the conditional mean, given the measurement, of the linear regression residual. Since $Ae=0$, applying $A$ isolates the scalar in parentheses. The two vector terms need not be orthogonal.

Under additive Gaussian noise it is classical that, among scalar inputs of positive finite variance, an affine conditional mean characterizes a nondegenerate Gaussian input \citep{akyol2012,alghamdi2021}. For completeness we give the argument at a fixed diffusion state and spell out the additional regression condition needed for the vector update. Throughout, conditional means are defined by Bayes' rule, whose denominator is positive for every $y$.

\begin{proposition}\label{prop:exact}
Suppose $Z$ has finite second moments conditional on $u$, $V>0$ and $R>0$. Under independent Gaussian measurement noise, MMPS gives the exact mean displacement for every $y$ at this state if and only if $U$ is Gaussian and $\E[Z\mid U]$ is affine in $U$ almost surely.
\end{proposition}
\begin{proof}
If the two conditions hold, Gaussian conditioning makes the parentheses in \eqref{eq:decomp} zero, and the affine regression has slope $C/V$. Thus $\E[e\mid U]=0$, giving $\E[e\mid y]=0$ by conditional independence. Conversely, applying $A$ to \eqref{eq:decomp} under exactness gives $\E[U\mid y]=a+V(y-a)/(V+R)$. Tweedie's formula \citep{efron2011} gives $\E[U\mid y]=y+R\,\partial_y\log p_Y(y)$. Consequently $\partial_y\log p_Y(y)=-(y-a)/(V+R)$, so $Y$ is Gaussian. Division of characteristic functions gives $U\sim\N(a,V)$. Now $\E[e\mid y]=0$. Multiplying by $p_Y(y)$ gives the zero convolution of the finite vector measure $\E[e\mid U=v]\,P_U(dv)$ with the observation noise density. The Fourier transform of the measure is zero since the Gaussian transform never vanishes. Uniqueness for finite measures gives $\E[e\mid U]=0$ almost surely, as required.
\end{proof}

For the KDE, $U$ given $u$ is the sum of a Gaussian and an independent discrete shift with finite support. If at least two projected centers differ, the shift is nonconstant, and the same characteristic function argument shows that the sum cannot be Gaussian. Proposition~\ref{prop:exact} concerns exactness only and gives no lower bound on the size of the approximation error.

To see the role of the regression, let $U\sim\N(0,1)$ and $Z=(U,U^2-1)\tr$, with the first coordinate observed. The second component of $C$ vanishes, yet the exact displacement in that component is $(y^2-1-R)/(1+R)^2$. Even a Gaussian observed marginal can thus require an update outside the covariance direction. The example concerns a conditional distribution at a single state.

\begingroup\small\raggedright

\endgroup
\end{document}